\documentclass[twoside,12pt]{amsart}
\usepackage{mathrsfs}
\usepackage{amsfonts}
\usepackage[utf8]{inputenc}
\usepackage{amsmath}
\usepackage{float}
\usepackage{graphicx}
\usepackage{booktabs}
\usepackage{subfig}
\usepackage{bbold}
\usepackage{color}
\usepackage[shortlabels]{enumitem}
\usepackage[colorlinks=true,linkcolor=blue]{hyperref}
\usepackage[square,sort,comma,numbers]{natbib}

\usepackage{cleveref}

\numberwithin{equation}{section}
\newtheorem{theorem}{Theorem}[section]
\newtheorem{lemma}[theorem]{Lemma}
\newtheorem{corollary}[theorem]{Corollary}
\newtheorem{proposition}[theorem]{Proposition}

\newtheorem{remark}[theorem]{Remark}
\newtheorem{example}[theorem]{Example}
\newcommand{\R}{\mathbb{R}}

\newcommand{\mH}{\mathcal{H}}

\newcommand{\norm}[1]{\left\|#1\right\|}
\newcommand{\abs}[1]{\left| #1 \right|}
\newcommand{\lrp}[1]{\left(#1\right)}

\newcommand{\lrc}[1]{\left[ #1 \right]}

\def\d{\,{\mathrm{d}}}

\everymath{\displaystyle}

\title[Dunkl--Hausdorff operators, wavelets and frames]{Wiener's lemma, spectrum and frames for Dunkl--Hausdorff operators and the Dunkl wavelet transform}

\date{}

\begin{document}
\author[H. Lamouchi]{Haithem Lamouchi}
\address{Faculty of Sciences of Tunis, University of Tunis El Manar, Tunis 2092, Tunisia}
\email{haithem.lamouchi@fst.utm.tn}

\author[F. Soltani]{Fethi Soltani}
\address{Facult\'e des Sciences de Tunis, Laboratoire d'Analyse Math\'ematique et Applications (LR11ES11), Universit\'e de Tunis El Manar, Tunis 2092, Tunisia}
\address{Ecole Nationale d'Ing\'{e}nieurs de Carthage, Universit\'{e} de Carthage, Tunis 2035,
Tunisia}
\email{fethi.soltani@fst.utm.tn}

\begin{abstract}
The Hausdorff operator $H_{\phi}$ and its adjoint $H^{\ast}_{\phi}$ associated with the multidimensional Dunkl transform are studied on the weighted Lebesgue spaces $L^p(\mathbb{R}^d,\mu_k)$, $1\leq p<\infty$, by means of their symbol, which is a Mellin transform of $\phi$. It is shown that on $L^2(\mathbb{R}^d,\mu_k)$ the operator $H_{\phi}$ is unitarily equivalent to a Fourier multiplier in the logarithmic radial variable, and the Dunkl wavelet transforms of $H_{\phi}f$ and of $H^{\ast}_{\phi}f$ are expressed by means of the Dunkl wavelet transform of $f$. Next, an invertibility criterion of Wiener type is proved, namely the operator $I+H_{\psi}$ is invertible on $L^p(\mathbb{R}^d,\mu_k)$ if and only if its symbol does not vanish, and its inverse is then again of the form $I+H_{\chi}$. As a consequence, the spectrum of $H_{\phi}$ is determined, and it is a circle for the Dunkl--Hardy operator. Finally, it is shown that $H_{\phi}$ never sends a frame of $L^2(\mathbb{R}^d,\mu_k)$ to a frame, while $I+H_{\psi}$ does so exactly when its symbol does not vanish, the canonical dual frame being then given by a Hausdorff operator, and a continuous version of this result for the Dunkl wavelet transform is obtained.
\end{abstract}
\keywords{Dunkl transform; Dunkl--Hausdorff operators; Mellin symbol; Dunkl wavelet transform; Wiener's lemma; spectrum; frames}
\subjclass[2020]{44A05, 47G10, 42B10, 42C15, 42C40, 47A10}
\maketitle

\section{Introduction}

Let $\phi$ be a measurable function on $\mathbb{R}_+:=(0,\infty)$. On the real line, the Hausdorff operator associated with $\phi$ is
$$f\longmapsto\int_{\mathbb{R}_+}f\Big(\frac{x}{t}\Big)\frac{\phi(t)}{t}\d t,\quad x\in\mathbb{R},$$
and, for suitable choices of $\phi$, this class contains the Hardy operator and its adjoint, the Ces\`aro operators and the Riemann--Liouville fractional integral. These operators were introduced by Georgakis \cite{Ge92}, and their boundedness on Hardy and Lebesgue spaces was studied by Liflyand and M\'oricz \cite{Li00}, Brown and M\'oricz \cite{Br02}, Lerner and Liflyand \cite{Le07}, Weisz \cite{We04}, Andersen \cite{An03} and Chen and Zhu \cite{Ch14}. A general definition of Hausdorff operators on Euclidean spaces was proposed by Karapetyants and Liflyand \cite{KL20}, and we refer to the survey articles \cite{Li13,LM24} for the main results and for further references. In \cite{Mi20}, Mirotin showed that a normal Hausdorff operator on $L^2(\mathbb{R}^n)$ is unitarily equivalent to the multiplication by a matrix-valued function, its symbol, and in \cite{Mi19} the invertibility and the spectrum of normal Hausdorff operators on Lebesgue spaces were studied by means of this symbol.

The Dunkl transform $\mathscr{F}_k$, associated with a finite reflection group $G$ on $\mathbb{R}^d$ and a nonnegative multiplicity function $k$, was introduced by Dunkl \cite{Du92} and studied by de Jeu \cite{de93}. It is an isometry of $L^2(\mathbb{R}^d,\mu_k)$, where $\d\mu_k=c_kw_k\d y$ and the weight $w_k$ is $G$-invariant and homogeneous of degree $2\gamma\geq0$ (see \Cref{sec:Dunkl_Harmonics}). The measure $\mu_k$ being homogeneous of degree $2\gamma+d$, the Dunkl--Hausdorff operator and its adjoint with respect to the inner product of $L^2(\mathbb{R}^d,\mu_k)$ are
$$H_{\phi}f(x):=\int_{\mathbb{R}_+}f\Big(\frac{x}{t}\Big)\frac{\phi(t)}{t^{2\gamma+d}}\d t,\qquad H^{\ast}_{\phi}f(x)=\int_{\mathbb{R}_+}f(tx)\overline{\phi(t)}\d t,\quad x\in\mathbb{R}^d.$$
In rank one, Daher and Saadi studied the Dunkl--Hausdorff operator on the Hardy space $H^1_{\alpha}(\mathbb{R})$ \cite{Da19} and in connection with the continuous Dunkl wavelet transform \cite{Da20}, and Jain, Fiorenza and Jain \cite{Ja21} characterized its boundedness on weighted Lebesgue spaces and computed its norm for a class of weights. In several dimensions, sufficient conditions for the boundedness of $H_{\phi}$ on $L^p(\mathbb{R}^d,\mu_k)$ and the formula for $H^{\ast}_{\phi}$ were given by Daher and Saadi \cite{DS20}, and radially decreasing functions and monotone weights were considered by Jain, Singh, Madan and Jain \cite{Ja24}. We also refer to Mondal and Poria \cite{Mo22} for the Opdam--Cherednik transform, and to Soltani and Homrane \cite{SoHo25}, where Hausdorff operators and the wavelet transform are studied for the multidimensional Fourier--Bessel transform. In \cite{LS-A}, we proved that for nonnegative $\phi$ the norms of $H_{\phi}$ and $H^{\ast}_{\phi}$ on $L^p(\mathbb{R}^d,\mu_k)$ are explicit integrals of $\phi$, and we studied the Dunkl--Wigner transform of $H_{\phi}f$ and the Parseval--Goldstein relations for $H_{\phi}$.

Our purpose in this work is to study $H_{\phi}$ on $L^p(\mathbb{R}^d,\mu_k)$ by means of its symbol, and to apply it to the Dunkl wavelet transform and to frames of $L^2(\mathbb{R}^d,\mu_k)$. Writing $x=e^u\theta$ with $u\in\mathbb{R}$ and $\theta\in S^{d-1}$, the operator $H_{\phi}$ becomes a convolution in the variable $u$, and its symbol on $L^p(\mathbb{R}^d,\mu_k)$ is the Mellin transform
$$m_{\phi,p}(\xi)=\int_{\mathbb{R}_+}\phi(t)\,t^{-(2\gamma+d)(1-\frac{1}{p})-i\xi}\d t,\quad\xi\in\mathbb{R}.$$

More precisely, in \Cref{sec:Dunkl_Hausdorff_Op} we recall the boundedness of $H_{\phi}$ and $H^{\ast}_{\phi}$ on $L^p(\mathbb{R}^d,\mu_k)$, and we show that on $L^2(\mathbb{R}^d,\mu_k)$ the operator $H_{\phi}$ is unitarily equivalent to the multiplication by $m_{\phi,2}$, so that
$$\|H_{\phi}\|_{L^2(\mathbb{R}^d,\mu_k)\to L^2(\mathbb{R}^d,\mu_k)}=\sup_{\xi\in\mathbb{R}}|m_{\phi,2}(\xi)|.$$
This result is of the type obtained by Mirotin \cite{Mi20} in the Euclidean case. In \Cref{sec:Dunkl_Wavelet}, we express the Dunkl wavelet transform of $H_{\phi}f$ and of $H^{\ast}_{\phi}f$ by means of the Dunkl wavelet transform $W_g(f)$ of $f$, namely
$$W_g(H_{\phi}f)(a,b)=\int_{\mathbb{R}_+}W_g(f)\Big(\frac{a}{t},\frac{b}{t}\Big)\frac{\phi(t)}{t^{2\gamma+d}}\d t,\quad(a,b)\in\mathbb{R}_+\times\mathbb{R}^d,$$
which is the multidimensional analogue of a relation obtained on the real line in \cite{Da20}. In \Cref{sec:Frames}, we prove a theorem of Wiener type, namely that the operator $I+H_{\psi}$ is invertible on $L^p(\mathbb{R}^d,\mu_k)$ if and only if $1+m_{\psi,p}$ does not vanish on $\mathbb{R}$, and that its inverse is then again of the form $I+H_{\chi}$. We deduce that the spectrum of $H_{\phi}$ on $L^p(\mathbb{R}^d,\mu_k)$ is $m_{\phi,p}(\mathbb{R})\cup\{0\}$, which is a circle for the Dunkl--Hardy operator, and that $H_{\phi}$ is not compact unless $\phi=0$ almost everywhere. Finally, we show that $H_{\phi}$ never sends a frame of $L^2(\mathbb{R}^d,\mu_k)$ to a frame, while $I+H_{\psi}$ does so exactly when $1+m_{\psi,2}$ does not vanish, the canonical dual frame being then given by a Hausdorff operator, and we give the continuous analogue of this result for the Dunkl wavelet transform. Some concluding remarks are given in \Cref{sec:Conclusion}.

\section{The Dunkl harmonic analysis}\label{sec:Dunkl_Harmonics}

In this section we collect the facts of Dunkl harmonic analysis which are used in this paper, and we refer to \cite{de93,Du91,Du92,Ro03} for more details. The space $\mathbb{R}^d$ is equipped with the Euclidean inner product $\langle\cdot,\cdot\rangle$ and the norm $|y|:=\sqrt{\langle y,y\rangle}$. For $\alpha\in\mathbb{R}^d\backslash\{0\}$, we denote by
$$\sigma_\alpha y:=y-\frac{2\langle\alpha,y\rangle}{|\alpha|^2}\,\alpha,\quad y\in\mathbb{R}^d,$$
the orthogonal reflection with respect to the hyperplane $H_\alpha$ orthogonal to $\alpha$. Let $\Re$ be a root system in $\mathbb{R}^d$, that is, a finite subset of $\mathbb{R}^d\backslash\{0\}$ such that $\Re\cap\mathbb{R}\alpha=\{-\alpha,\alpha\}$ and $\sigma_\alpha(\Re)=\Re$ for every $\alpha\in\Re$, normalized by $|\alpha|^2=2$. The reflections $\sigma_\alpha$, $\alpha\in\Re$, generate a finite subgroup $G$ of the orthogonal group $O(d)$, called the reflection group of $\Re$. We fix $\beta\in\mathbb{R}^d\backslash\cup_{\alpha\in\Re}H_\alpha$ and the positive subsystem $\Re_+:=\{\alpha\in\Re:\langle\alpha,\beta\rangle>0\}$, so that $\Re$ is the disjoint union of $\Re_+$ and $-\Re_+$.

A multiplicity function on $\Re$ is a $G$-invariant function $k:\Re\rightarrow\mathbb{C}$. Throughout this paper, we assume that $k(\alpha)\geq0$ for all $\alpha\in\Re$, and we put $\gamma:=\sum_{\alpha\in\Re_+}k(\alpha)$. The weight function
$$w_k(y):=\prod_{\alpha\in\Re_+}|\langle\alpha,y\rangle|^{2k(\alpha)},\quad y\in\mathbb{R}^d,$$
is $G$-invariant and homogeneous of degree $2\gamma$. We denote by $\mu_k$ the measure on $\mathbb{R}^d$ given by $\d\mu_k(y):=c_kw_k(y)\d y$, where $c_k$ is the Mehta-type constant
$$c_k:=\left[\int_{\mathbb{R}^d}e^{-|y|^2/2}w_k(y)\d y\right]^{-1},$$
and by $L^p(\mathbb{R}^d,\mu_k)$, $1\leq p\leq\infty$, the corresponding Lebesgue spaces, with the norms
$$\|f\|_{L^p(\mathbb{R}^d,\mu_k)}:=\left[\int_{\mathbb{R}^d}|f(y)|^p\d\mu_k(y)\right]^{1/p},\quad 1\leq p<\infty,\qquad \|f\|_{L^{\infty}(\mathbb{R}^d,\mu_k)}:=\mathop{\rm ess\,sup}_{y\in\mathbb{R}^d}|f(y)|.$$
The space $L^2(\mathbb{R}^d,\mu_k)$, with the inner product $\langle f,g\rangle_{L^2(\mathbb{R}^d,\mu_k)}:=\int_{\mathbb{R}^d}f\,\overline{g}\d\mu_k$, is a Hilbert space. Since $w_k(-y)=w_k(y)$ and $w_k(ty)=t^{2\gamma}w_k(y)$ for $t>0$, the measure $\mu_k$ is invariant under $y\mapsto-y$, and
\begin{equation}\label{eq:homogeneity_mu_k}
\int_{\mathbb{R}^d}f\Big(\frac{y}{t}\Big)\d\mu_k(y)=t^{2\gamma+d}\int_{\mathbb{R}^d}f(y)\d\mu_k(y),\quad t>0,
\end{equation}
for every nonnegative measurable function $f$ on $\mathbb{R}^d$.

The Dunkl operators $\mathscr{D}_j$, $j=1,\ldots,d$, associated with $G$ and $k$ are the difference-differential operators defined, for a function $f$ of class $C^1$ on $\mathbb{R}^d$, by
$$\mathscr{D}_jf(y):=\frac{\partial f}{\partial y_j}(y)+\sum_{\alpha\in\Re_+}k(\alpha)\alpha_j\,\frac{f(y)-f(\sigma_\alpha y)}{\langle\alpha,y\rangle}.$$
For $x\in\mathbb{R}^d$, the system
$$\mathscr{D}_ju(x,\cdot)(y)=x_ju(x,y),\quad j=1,\ldots,d,\qquad u(x,0)=1,$$
has a unique analytic solution $y\mapsto E_k(x,y)$ on $\mathbb{R}^d$, called the Dunkl kernel \cite{Du91,de93}. The function $E_k$ extends to a holomorphic function on $\mathbb{C}^d\times\mathbb{C}^d$, and for $z,w\in\mathbb{C}^d$ and $\lambda\in\mathbb{C}$ we have (see \cite[Proposition 2.33]{Ro03})
\begin{equation}\label{eq:kernel_symmetry}
E_k(z,w)=E_k(w,z),\qquad E_k(\lambda z,w)=E_k(z,\lambda w).
\end{equation}
Moreover, by \cite{Ro99}, for every $x\in\mathbb{R}^d$ there exists a probability measure $\eta_x$ on $\mathbb{R}^d$, with support contained in the closed ball $\overline{B}(0,|x|)$ of center $0$ and radius $|x|$, such that
$$E_k(x,w)=\int_{\mathbb{R}^d}e^{\langle w,z\rangle}\d\eta_x(z),\quad w\in\mathbb{C}^d,$$
where $\langle w,z\rangle:=\sum_{j=1}^dw_jz_j$. Since $E_k(\pm ix,y)=E_k(x,\pm iy)$ by \eqref{eq:kernel_symmetry}, we deduce that
\begin{equation}\label{eq:ineq_Dunkl_kernel}
|E_k(\pm ix,y)|\leq1,\quad x,y\in\mathbb{R}^d.
\end{equation}

The Dunkl transform was introduced by Dunkl in \cite{Du92} and studied further by de Jeu in \cite{de93}. For $f\in L^1(\mathbb{R}^d,\mu_k)$, it is defined by
\begin{equation}\label{eq:def_Dunkl_transform}
\mathscr{F}_k(f)(x):=\int_{\mathbb{R}^d}E_k(-ix,y)f(y)\d\mu_k(y),\quad x\in\mathbb{R}^d.
\end{equation}
For $k=0$, we have $E_0(-ix,y)=e^{-i\langle x,y\rangle}$ and $\d\mu_0(y)=(2\pi)^{-d/2}\d y$, so that $\mathscr{F}_0$ is the Fourier transform
$$\mathscr{F}(f)(x):=(2\pi)^{-d/2}\int_{\mathbb{R}^d}e^{-i\langle x,y\rangle}f(y)\d y,\quad x\in\mathbb{R}^d.$$
We shall use the following properties of $\mathscr{F}_k$.

\begin{theorem}[\cite{Du92,de93}]\label{theo:Dunkl_transform}
\begin{enumerate}[label=(\roman*)]
 \item Boundedness from $L^1$ into $L^\infty$. For all $f\in L^1(\mathbb{R}^d,\mu_k)$, the function $\mathscr{F}_k(f)$ is continuous on $\mathbb{R}^d$ and
 $$\|\mathscr{F}_k(f)\|_{L^{\infty}(\mathbb{R}^d,\mu_k)}\leq\|f\|_{L^1(\mathbb{R}^d,\mu_k)}.$$
 \item Plancherel formula. The Dunkl transform $\mathscr{F}_k$ extends uniquely to an isometric isomorphism of $L^2(\mathbb{R}^d,\mu_k)$ onto itself. In particular,
   \begin{equation}\label{eq:F_k_Plancherel}
    \|f\|_{L^2(\mathbb{R}^d,\mu_k)}=\|\mathscr{F}_k(f)\|_{L^2(\mathbb{R}^d,\mu_k)}.
   \end{equation}
 \item Inversion formula. Let $f\in L^1(\mathbb{R}^d,\mu_k)$ be such that $\mathscr{F}_k(f)\in L^1(\mathbb{R}^d,\mu_k)$. Then
  \begin{equation}\label{eq:F_k_inversion_formula_L1}
   f(y)=\int_{\mathbb{R}^d}E_k(ix,y)\mathscr{F}_k(f)(x)\d\mu_k(x),\quad\mbox{a.e. }y\in\mathbb{R}^d.
  \end{equation}
\end{enumerate}
\end{theorem}

Following Thangavelu and Xu \cite{Th05}, the Dunkl translation operators $\tau_x$, $x\in\mathbb{R}^d$, are defined on $L^2(\mathbb{R}^d,\mu_k)$ by
\begin{equation}\label{eq:def_translation_Op}
\mathscr{F}_k(\tau_xf)(y)=E_k(ix,y)\mathscr{F}_k(f)(y),\quad y\in\mathbb{R}^d.
\end{equation}
For $k=0$, we get the ordinary translation $\tau_xf=f(x+\cdot)$, since $\mathscr{F}\big(f(x+\cdot)\big)(y)=e^{i\langle x,y\rangle}\mathscr{F}(f)(y)$. By \eqref{eq:ineq_Dunkl_kernel} and \eqref{eq:F_k_Plancherel}, relation \eqref{eq:def_translation_Op} defines $\tau_xf$ in $L^2(\mathbb{R}^d,\mu_k)$, and
\begin{equation}\label{eq:translation_bdd_L2_L2}
\|\tau_xf\|_{L^2(\mathbb{R}^d,\mu_k)}\leq\|f\|_{L^2(\mathbb{R}^d,\mu_k)},\quad f\in L^2(\mathbb{R}^d,\mu_k).
\end{equation}

The Dunkl convolution product of two functions $f$ and $g$ in $L^2(\mathbb{R}^d,\mu_k)$ is defined by
\begin{equation}\label{eq:def_convolution_product}
f\ast_kg(x):=\int_{\mathbb{R}^d}\tau_xf(-y)g(y)\d\mu_k(y),\quad x\in\mathbb{R}^d.
\end{equation}
For $k=0$, it reduces to the convolution $f\ast g(x)=(2\pi)^{-d/2}\int_{\mathbb{R}^d}f(x-y)g(y)\d y$. By the Cauchy--Schwarz inequality, \eqref{eq:translation_bdd_L2_L2} and the invariance of $\mu_k$ under $y\mapsto-y$, the function $f\ast_kg$ is bounded and
$$\|f\ast_kg\|_{L^{\infty}(\mathbb{R}^d,\mu_k)}\leq\|f\|_{L^2(\mathbb{R}^d,\mu_k)}\|g\|_{L^2(\mathbb{R}^d,\mu_k)}.$$
Moreover, $f\ast_kg=g\ast_kf$, and
\begin{equation}\label{eq:convolution_inverse_using_Fk_L2}
f\ast_kg=\mathscr{F}^{-1}_k\big(\mathscr{F}_k(f)\mathscr{F}_k(g)\big),
\end{equation}
where the right-hand side is given by the integral in \eqref{eq:F_k_inversion_formula_L1}, the function $\mathscr{F}_k(f)\mathscr{F}_k(g)$ being in $L^1(\mathbb{R}^d,\mu_k)$.

We shall also use the following form of the inversion formula on $L^1(\mathbb{R}^d,\mu_k)\cap L^2(\mathbb{R}^d,\mu_k)$.

\begin{lemma}\label{lem:kernel_facts}
For $u\in L^1(\mathbb{R}^d,\mu_k)\cap L^2(\mathbb{R}^d,\mu_k)$, we have
\begin{equation}\label{eq:inverse_L1L2}
\mathscr{F}^{-1}_k(u)(z)=\int_{\mathbb{R}^d}E_k(i\xi,z)\,u(\xi)\d\mu_k(\xi),\quad \mbox{a.e. } z\in\mathbb{R}^d,
\end{equation}
where $\mathscr{F}^{-1}_k$ is the inverse of the isometric isomorphism $\mathscr{F}_k$ of $L^2(\mathbb{R}^d,\mu_k)$.
\end{lemma}

\begin{proof}
By \cite[Theorem 2.1 (ii)]{So15}, $\mathscr{F}_k$ is a bijection of $\mathcal{S}(\mathbb{R}^d)$ onto itself. Let $u\in\mathcal{S}(\mathbb{R}^d)$ and $f:=\mathscr{F}^{-1}_k(u)\in\mathcal{S}(\mathbb{R}^d)$. By the inversion formula \eqref{eq:F_k_inversion_formula_L1}, $f(z)=\int_{\mathbb{R}^d}E_k(i\xi,z)u(\xi)\d\mu_k(\xi)$, which is \eqref{eq:inverse_L1L2} for $u\in\mathcal{S}(\mathbb{R}^d)$. Now let $u\in L^1(\mathbb{R}^d,\mu_k)\cap L^2(\mathbb{R}^d,\mu_k)$, and let $(u_n)_n$ be a sequence of $\mathcal{S}(\mathbb{R}^d)$ which converges to $u$ both in $L^1(\mathbb{R}^d,\mu_k)$ and in $L^2(\mathbb{R}^d,\mu_k)$. By \eqref{eq:ineq_Dunkl_kernel}, the right-hand side of \eqref{eq:inverse_L1L2} for $u_n$ converges uniformly to the one for $u$, and by \eqref{eq:F_k_Plancherel}, $\mathscr{F}^{-1}_k(u_n)\to\mathscr{F}^{-1}_k(u)$ in $L^2(\mathbb{R}^d,\mu_k)$. Passing to a subsequence which converges almost everywhere, we obtain \eqref{eq:inverse_L1L2}.
\end{proof}

\section{Dunkl--Hausdorff operators and their symbol}\label{sec:Dunkl_Hausdorff_Op}

In this section we recall the results on the Dunkl--Hausdorff operator $H_{\phi}$ and its adjoint which are used in this paper, and we show that $H_{\phi}$ is a convolution operator in the logarithmic radial variable, whose symbol is a Mellin transform of $\phi$.

 Let $f\in L^p(\mathbb{R}^d,\mu_k)$, for $1\leq p< \infty$ and $t>0$. Then the dilation function $f_t$ given by
 \begin{equation}\label{eq:def_dilatation_ft}
  f_t(x):=\frac{1}{t^{2\gamma+d}}f\left(\frac{x}{t}\right),\quad x\in \mathbb{R}^d,
 \end{equation}
 satisfies, by \eqref{eq:homogeneity_mu_k},
\begin{equation}\label{eq:norm_Lp_dilatation}
\|f_t\|_{L^p(\mathbb{R}^d,\mu_k)}= \frac{1}{t^{\lrp{2\gamma+d}\lrp{1-1/p}}}\|f\|_{L^p(\mathbb{R}^d,\mu_k)}.
\end{equation}

Let $\phi$ be a measurable function on $\mathbb{R}_+$. For a measurable function $f$ on $\mathbb{R}^d$, we define the Dunkl--Hausdorff operator $H_{\phi}$ by
\begin{equation}\label{eq:def_Hausdorf_Op}
H_{\phi}f(x):=\int_{\mathbb{R}_+}f_t\lrp{x}\phi\lrp{t}\d t=\int_{\mathbb{R}_+}f\left(\frac{x}{t}\right)\frac{\phi(t)}{t^{2\gamma+d}}\d t,
\end{equation}
at every point $x\in\mathbb{R}^d$ where this integral converges absolutely. Sufficient conditions for the boundedness of multidimensional Dunkl--Hausdorff operators on $L^p(\mathbb{R}^d,\mu_k)$ were given by Daher and Saadi in \cite{DS20}. We state the result in the form used below, and we refer to \cite{DS20} and \cite{LS-A} for its proof.

\begin{theorem}\label{theo:Hausdorff_Bdd_Lp}
Let $1\leq p\leq \infty$ and $\phi$ be a measurable function on $\mathbb{R}_+$ satisfying
\begin{equation}\label{eq:condition_C_phi_p}
C_{\phi,p}:=\int_{\mathbb{R}_+}\frac{|\phi(t)|}{t^{\lrp{2\gamma+d}\lrp{1-1/p}}}\d t<\infty.
\end{equation}
Then the Hausdorff operator $H_{\phi}$ is bounded on $L^p(\mathbb{R}^d,\mu_k)$ and we have
\begin{equation}\label{eq:bdd_Hausdorff_Lp}
\|H_{\phi}f\|_{L^p(\mathbb{R}^d,\mu_k)}\leq C_{\phi,p}\|f\|_{L^p(\mathbb{R}^d,\mu_k)}.
\end{equation}
\end{theorem}

\begin{lemma}\label{lem:dilation_Fourier}
Let $t>0$. For $f\in L^1(\mathbb{R}^d,\mu_k)$, we have
\begin{equation}\label{eq:fourier_of_dilation}
\mathscr{F}_k(f_t)(x)=\mathscr{F}_k(f)(tx),\quad x\in\mathbb{R}^d,
\end{equation}
and this relation holds almost everywhere for $f\in L^2(\mathbb{R}^d,\mu_k)$.
\end{lemma}

\begin{proof}
Let $f\in L^1(\mathbb{R}^d,\mu_k)$. The change of variables $y=tu$, relation \eqref{eq:homogeneity_mu_k} and relation \eqref{eq:kernel_symmetry} give
$$\mathscr{F}_k(f_t)(x)=\int_{\mathbb{R}^d}E_k(-ix,tu)f(u)\d\mu_k(u)=\int_{\mathbb{R}^d}E_k(-itx,u)f(u)\d\mu_k(u)=\mathscr{F}_k(f)(tx).$$
By \eqref{eq:norm_Lp_dilatation} and \eqref{eq:F_k_Plancherel}, the maps $f\mapsto\mathscr{F}_k(f_t)$ and $f\mapsto\mathscr{F}_k(f)(t\,\cdot)$ are bounded on $L^2(\mathbb{R}^d,\mu_k)$, with norm $t^{-(2\gamma+d)/2}$, and they coincide on the dense subspace $L^1(\mathbb{R}^d,\mu_k)\cap L^2(\mathbb{R}^d,\mu_k)$. Hence \eqref{eq:fourier_of_dilation} holds on $L^2(\mathbb{R}^d,\mu_k)$.
\end{proof}

Let $f,g\in L^2(\mathbb{R}^d,\mu_k)$, and let $\phi$ be a measurable function on $\mathbb{R}_+$ satisfying $C_{\phi,2}<\infty$. We define the adjoint operator $H^{\ast}_{\phi}$ by the relation $$\int_{\mathbb{R}^d}H^{\ast}_{\phi}f(x)\overline{g(x)}\d \mu_k(x)=\int_{\mathbb{R}^d}f(x)\overline{H_{\phi}g(x)}\d \mu_k(x).$$ The following formula is given in \cite{DS20}, see also \cite{LS-A}.

\begin{theorem}\label{theo:Hausdorff_adjoint_formula}
Let $f\in L^2(\mathbb{R}^d,\mu_k)$, and let $\phi$ be a measurable function on $\mathbb{R}_+$ satisfying $C_{\phi,2}<\infty$. Then
\begin{equation}\label{eq:H_phi_Adjoint_Hausdorff}
H^{\ast}_{\phi}f(x)=\int_{\mathbb{R}_+}f(tx)\overline{\phi(t)}\d t.
\end{equation}
\end{theorem}

\begin{remark}\label{rqe:Hausdorff_Adjoint_Bdd_Lp}\rm
Let $1\leq p\leq\infty$, and let $\phi$ be a measurable function on $\mathbb{R}_+$ such that
$$C^*_{\phi,p}:=\int_{\mathbb{R}_+}\frac{|\phi(t)|}{t^{(2\gamma+d)/p}}\d t<\infty.$$
Since $\|f(t\,\cdot)\|_{L^p(\mathbb{R}^d,\mu_k)}=t^{-(2\gamma+d)/p}\|f\|_{L^p(\mathbb{R}^d,\mu_k)}$ by \eqref{eq:homogeneity_mu_k}, Minkowski's inequality for integrals shows, as for \Cref{theo:Hausdorff_Bdd_Lp}, that the operator $H^*_\phi$ given by \eqref{eq:H_phi_Adjoint_Hausdorff} is bounded on $L^p(\mathbb{R}^d,\mu_k)$, and
\begin{equation}\label{eq:bdd_adjoint_Hausdorff_Lp}
\norm{H^*_\phi f}_{L^p\lrp{\R^d,\mu_k}}\leq C^*_{\phi,p}\norm{f}_{L^p\lrp{\R^d,\mu_k}}.
\end{equation}
For $1\leq p\leq \infty$, we have $C^*_{\phi,p}=C_{\phi,p'}$, where $p'=\frac{p}{p-1}$.
\end{remark}

The next proposition is proved in \cite{LS-A}, and it shows that Theorem \ref{theo:Hausdorff_Bdd_Lp} and Remark \ref{rqe:Hausdorff_Adjoint_Bdd_Lp} are sharp for nonnegative $\phi$.

\begin{proposition}[\cite{LS-A}]\label{prop:sharp_norms_A}
Let $1\leq p<\infty$ and let $\phi$ be nonnegative. Then $H_{\phi}$ is bounded on $L^p(\mathbb{R}^d,\mu_k)$ if and only if $C_{\phi,p}<\infty$, and then its norm is $C_{\phi,p}$. The same holds for $H^{\ast}_{\phi}$ with $C^{\ast}_{\phi,p}$.
\end{proposition}

\subsection{The symbol of \texorpdfstring{$H_{\phi}$}{H phi}}

Let $\varsigma$ be the surface measure on the unit sphere $S^{d-1}$ (the counting measure on $S^0=\{-1,1\}$ when $d=1$), and put $\varsigma_k:=c_kw_k\,\varsigma$, which is a finite measure on $S^{d-1}$. Since $w_k$ is homogeneous of degree $2\gamma$, polar coordinates give
$$\int_{\mathbb{R}^d}F\d\mu_k=\int_{S^{d-1}}\int_{\mathbb{R}_+}F(r\theta)\,r^{2\gamma+d-1}\d r\d\varsigma_k(\theta)$$
for every nonnegative measurable function $F$. Hence, for $1\leq p<\infty$, the map $U_p$ defined by $U_pf(\theta,u):=e^{(2\gamma+d)u/p}f(e^u\theta)$ is a positivity preserving isometry of $L^p(\mathbb{R}^d,\mu_k)$ onto the space $L^p(S^{d-1}\times\mathbb{R},\varsigma_k\otimes\d u)$.

\begin{lemma}\label{lem:Mellin}
Let $1\leq p<\infty$, let $\phi$ be a measurable function on $\mathbb{R}_+$, and put
$$K_p(v):=\phi(e^v)\,e^{v(1-(2\gamma+d)(1-\frac{1}{p}))},\qquad K^{\ast}_p(v):=\overline{\phi(e^v)}\,e^{v(1-\frac{2\gamma+d}{p})},\quad v\in\mathbb{R}.$$
Then $\int_{\mathbb{R}}|K_p(v)|\d v=C_{\phi,p}$ and $\int_{\mathbb{R}}|K^{\ast}_p(v)|\d v=C^{\ast}_{\phi,p}$. Moreover, for $f\in L^p(\mathbb{R}^d,\mu_k)$, we have
\begin{equation}\label{eq:Mellin_convolution}
\begin{aligned}
U_p(H_{\phi}f)(\theta,u)&=\int_{\mathbb{R}}U_pf(\theta,u-v)\,K_p(v)\d v,\\
U_p(H^{\ast}_{\phi}f)(\theta,u)&=\int_{\mathbb{R}}U_pf(\theta,u+v)\,K^{\ast}_p(v)\d v,
\end{aligned}
\end{equation}
for almost every $(\theta,u)\in S^{d-1}\times\mathbb{R}$, the first relation when $C_{\phi,p}<\infty$ and the second one when $C^{\ast}_{\phi,p}<\infty$.
\end{lemma}

\begin{proof}
The change of variables $s=e^v$ in \eqref{eq:def_Hausdorf_Op} and \eqref{eq:H_phi_Adjoint_Hausdorff} gives \eqref{eq:Mellin_convolution}, and the same change of variables in the integrals defining $C_{\phi,p}$ and $C^{\ast}_{\phi,p}$ gives the values of $\int_{\mathbb{R}}|K_p(v)|\d v$ and $\int_{\mathbb{R}}|K^{\ast}_p(v)|\d v$.
\end{proof}

\begin{proposition}\label{prop:L2_norm}
Let $\phi$ be a measurable function on $\mathbb{R}_+$ satisfying $C_{\phi,2}<\infty$. Then
$$\|H_{\phi}\|_{L^2(\mathbb{R}^d,\mu_k)\to L^2(\mathbb{R}^d,\mu_k)}=\|H^{\ast}_{\phi}\|_{L^2(\mathbb{R}^d,\mu_k)\to L^2(\mathbb{R}^d,\mu_k)}=\sup_{\xi\in\mathbb{R}}\Big|\int_{\mathbb{R}_+}\phi(s)\,s^{-\frac{2\gamma+d}{2}-i\xi}\d s\Big|.$$
\end{proposition}

\begin{proof}
For $p=2$, $U_2$ is unitary, and by Lemma \ref{lem:Mellin} and Plancherel's theorem in the variable $u$, the operator $H_{\phi}$ is unitarily equivalent to the multiplication by the bounded continuous function
$$\widehat{K_2}(\xi)=\int_{\mathbb{R}}K_2(v)\,e^{-iv\xi}\d v=\int_{\mathbb{R}_+}\phi(s)\,s^{-\frac{2\gamma+d}{2}-i\xi}\d s.$$
Hence $\|H_{\phi}\|=\sup_{\xi\in\mathbb{R}}|\widehat{K_2}(\xi)|$, and $\|H^{\ast}_{\phi}\|=\|H_{\phi}\|$ since $H^{\ast}_{\phi}$ is the adjoint of $H_{\phi}$ by Theorem \ref{theo:Hausdorff_adjoint_formula}.
\end{proof}

For nonnegative $\phi$, the supremum in Proposition \ref{prop:L2_norm} is attained at $\xi=0$ and is equal to $C_{\phi,2}$, in accordance with Proposition \ref{prop:sharp_norms_A}. For a complex valued $\phi$, it may be strictly smaller than $C_{\phi,2}$.

\section{Dunkl wavelet transform}\label{sec:Dunkl_Wavelet}

In this section we recall the definition of the Dunkl wavelet transform, and we establish its relations with the operators $H_{\phi}$ and $H^{\ast}_{\phi}$. Dunkl wavelets on the real line were used by Mourou \cite{Mou09}, and Daher and Saadi \cite{Da20} related the continuous Dunkl wavelet transform to the Dunkl--Hausdorff operator in rank one. In the multidimensional setting, the Dunkl wavelet transform is a particular case of the $(k,a)$-generalized wavelet transform of Mejjaoli \cite{Me20}. For generalized wavelets associated with hypergroups and singular differential operators, we refer to the book of Trim\`eche \cite{Tr97}.

We say that a function $g \in L^2(\mathbb{R}^d,\mu_k)$ is a \emph{Dunkl wavelet} if there exists a constant $\omega_g$ such that
\begin{equation}\label{eq:wavelet_Admissibility_condition}
0 < \omega_g = \int_{\mathbb{R}_+} \bigl|\mathscr{F}_k(g)(ax)\bigr|^2 \frac{\mathrm{d}a}{a} < \infty\quad\mbox{for almost every }x\in\mathbb{R}^d.
\end{equation}
The integral in \eqref{eq:wavelet_Admissibility_condition} does not change when $x$ is replaced by $rx$, $r>0$. Hence condition \eqref{eq:wavelet_Admissibility_condition} means that this integral is positive, finite and independent of the direction $x/|x|$. This is the case, for instance, when $\mathscr{F}_k(g)$ is a radial function, as in the next example. In general, the integral depends on $x/|x|$, even for $d=1$.

\begin{example}\rm
The function $g$ given by
$$g(y):=\int_{\mathbb{R}^d}|x|^2e^{-|x|^2}E_k\lrp{ix,y}\d \mu_k(x),\quad y\in \mathbb{R}^d,$$
is a Dunkl wavelet and $\omega_g=1/8$. Indeed, the function $u(x):=|x|^2e^{-|x|^2}$ belongs to $L^1(\mathbb{R}^d,\mu_k)\cap L^2(\mathbb{R}^d,\mu_k)$, and by Lemma \ref{lem:kernel_facts}, $g=\mathscr{F}^{-1}_k(u)$. Hence $g\in L^2(\mathbb{R}^d,\mu_k)$ and $\mathscr{F}_k(g)=u$. For $x\neq0$, the change of variables $s=a^2|x|^2$ gives
$$\int_{\mathbb{R}_+}\bigl|\mathscr{F}_k(g)(ax)\bigr|^2\frac{\d a}{a}=\int_{\mathbb{R}_+}a^4|x|^4e^{-2a^2|x|^2}\frac{\d a}{a}=\frac{1}{2}\int_{\mathbb{R}_+}s\,e^{-2s}\d s=\frac{1}{8}.$$
\end{example}

For a function $g \in L^2(\mathbb{R}^d,\mu_k)$ and for $(a,b) \in \mathbb{R}_+\times \mathbb{R}^d$ we denote by $g_{a,b}$ the function defined on $\mathbb{R}^d$ by
$$g_{a,b}(x) :=\tau_bg_a(-x),$$
where $\tau_b$  are the generalized translation operators given by \eqref{eq:def_translation_Op} and $g_a$ is the dilation of $g$ by $a$ defined in \eqref{eq:def_dilatation_ft}.

From relation \eqref{eq:translation_bdd_L2_L2} and \eqref{eq:norm_Lp_dilatation}  the function $g_{a,b}$ satisfies
\begin{equation}\label{eq:noyau_wavelet_ineq}
\|g_{a,b}\|_{L^2(\mathbb{R}^d,\mu_k)}\leq \frac{1}{a^{\gamma+d/2}}\|g\|_{L^2(\mathbb{R}^d,\mu_k)}.
\end{equation}

Let $g \in L^2(\mathbb{R}^d,\mu_k)$ be a Dunkl wavelet. We define for
$f\in L^2(\mathbb{R}^d,\mu_k)$, the Dunkl wavelet transform by
\begin{equation}\label{eq:def_wavelet_integral}
W_g(f)(a,b):= \int_{\mathbb{R}^d}f(x)g_{a,b}(x)\d\mu_k(x),
\end{equation}
which can also be written in the form
$$W_g(f)(a,b)=f\ast_k g_a(b),$$
where $\ast_k$ is the generalized convolution product given by \eqref{eq:def_convolution_product}.

From \eqref{eq:noyau_wavelet_ineq} and \eqref{eq:def_wavelet_integral} with H\"older's inequality we have
 $$\|W_g(f)(a,.)\|_{\infty}\leq \frac{1}{a^{\gamma+d/2}}\|f\|_{L^2(\mathbb{R}^d,\mu_k)}\|g\|_{L^2(\mathbb{R}^d,\mu_k)}.$$

From  \eqref{eq:F_k_inversion_formula_L1}, \eqref{eq:convolution_inverse_using_Fk_L2} and  \eqref{eq:fourier_of_dilation} we have
\begin{equation}\label{eq:representation_wavelet_fourier_inverse}
W_g(f)(a,b)=\int_{\mathbb{R}^d}\mathscr{F}_k(f)(x)\mathscr{F}_k(g)(ax)E_k\lrp{ix,b}\d \mu_k(x).
\end{equation}

We denote by $\nu_k$ the measure defined on $\mathbb{R}_+\times \mathbb{R}^d$ by
$$\d \nu_k(a,b):=\d \mu_k(b)\frac{\d a}{a},$$
and by $L^2(\mathbb{R}_+\times \mathbb{R}^d,\nu_k)$, the space of measurable functions $f$ on $\mathbb{R}_+\times \mathbb{R}^d$, such that $$\|f\|_{L^2(\mathbb{R}_+\times \mathbb{R}^d,\nu_k)}:=\lrc{\int_{\R_+}\int_{\R^d}\abs{f\lrp{a,b}}^2\d \nu_k\lrp{a,b}}^{1/2} <\infty.$$

The following Plancherel and Parseval formulas are of classical type, see \cite{Me20} for the $(k,a)$-generalized wavelet transform. We include the proof for completeness.

\begin{theorem}\label{theo:Wavelet_parseval_plancherel_formulas}
Let $g \in L^2(\mathbb{R}^d,\mu_k)$ be a Dunkl wavelet.
\begin{enumerate}[label=(\roman*)]
    \item Plancherel formula for $W_g$. For $f \in L^2(\mathbb{R}^d,\mu_k)$ we have
$$\|f\|^2_{L^2(\mathbb{R}^d,\mu_k)}=\frac{1}{\omega_g}\|W_g(f)\|^2_{L^2(\mathbb{R}_+\times \mathbb{R}^d,\nu_k)}.$$
    \item Parseval formula for $W_g$. For $f,h \in L^2(\mathbb{R}^d,\mu_k)$ we have
$$\langle f,h\rangle_{L^2(\mathbb{R}^d,\mu_k)}=\frac{1}{\omega_g}\langle W_g(f),W_g(h)\rangle_{L^2(\mathbb{R}_+\times \mathbb{R}^d,\nu_k)}.$$
\end{enumerate}
\end{theorem}
\begin{proof}
Let $f\in L^2(\mathbb{R}^d,\mu_k)$ and $a>0$, and put $u_a:=\mathscr{F}_k(f)\,\mathscr{F}_k(g)(a\,\cdot)$, which belongs to $L^1(\mathbb{R}^d,\mu_k)$ by the Cauchy--Schwarz inequality. By Tonelli's theorem and \eqref{eq:wavelet_Admissibility_condition},
$$\int_{\mathbb{R}_+}\|u_a\|^2_{L^2(\mathbb{R}^d,\mu_k)}\frac{\d a}{a}=\int_{\mathbb{R}^d}|\mathscr{F}_k(f)(x)|^2\Big(\int_{\mathbb{R}_+}|\mathscr{F}_k(g)(ax)|^2\frac{\d a}{a}\Big)\d\mu_k(x)=\omega_g\|f\|^2_{L^2(\mathbb{R}^d,\mu_k)},$$
hence $u_a\in L^2(\mathbb{R}^d,\mu_k)$ for almost every $a>0$. For such $a$, relation \eqref{eq:representation_wavelet_fourier_inverse} and Lemma \ref{lem:kernel_facts} give $W_g(f)(a,\cdot)=\mathscr{F}^{-1}_k(u_a)$, and by \eqref{eq:F_k_Plancherel},
$$\int_{\mathbb{R}^d}|W_g(f)(a,b)|^2\d\mu_k(b)=\|u_a\|^2_{L^2(\mathbb{R}^d,\mu_k)}.$$
We obtain (i) by integrating with respect to $\frac{\d a}{a}$, and (ii) follows from (i) by polarization.
\end{proof}

We obtain a relation between the Dunkl wavelet transform and the Dunkl--Hausdorff operators.
\begin{theorem}\label{theo:Wavelet_Hausdorff}
 Let $g \in L^2(\mathbb{R}^d,\mu_k)$ be a Dunkl wavelet, and let $\phi$ be a measurable function on $\mathbb{R}_+$ satisfying $C_{\phi,2}<\infty$. Then for $f \in  L^2(\mathbb{R}^d,\mu_k)$ we have
$$W_g(H_{\phi}f)(a,b)= \int_{\mathbb{R}_+}W_g(f)\lrp{\frac{a}{t},\frac{b}{t}}\frac{\phi(t)}{t^{2\gamma+d}}\d t.$$
\end{theorem}
 \begin{proof}
Let $g \in L^2(\mathbb{R}^d,\mu_k)$ be a Dunkl wavelet, and let $f \in  L^2(\mathbb{R}^d,\mu_k)$.
From \eqref{eq:bdd_Hausdorff_Lp}, we have $H_{\phi}f\in L^2(\mathbb{R}^d,\mu_k)$. Then by \eqref{eq:def_Hausdorf_Op} and \eqref{eq:def_wavelet_integral}, we get
\begin{align*}
W_g(H_{\phi}f)(a,b) &=\int_{\mathbb{R}^d}H_{\phi}f(x)g_{a,b}(x)\d \mu_k(x)\\
&=\int_{\mathbb{R}^d}\left[\int_{\mathbb{R}_+}f_t(x)\phi(t)\d t\right]g_{a,b}(x)\d \mu_k(x)
\\&=\int_{\mathbb{R}_+}\left[\int_{\mathbb{R}^d}f_t(x)g_{a,b}(x)\d \mu_k(x)\right]\phi(t)\d t
\\&=\int_{\mathbb{R}_+}W_g(f_t)(a,b)\phi(t)\d t.
\end{align*}
According to (\ref{eq:representation_wavelet_fourier_inverse}) we have
\begin{equation}\label{WDil}
W_g(f_t)(a,b)=\frac{1}{t^{2\gamma+d}}W_g(f)\lrp{\frac{a}{t},\frac{b}{t}}.
\end{equation}
Therefore we deduce that
$$W_g(H_{\phi}f)(a,b)= \int_{\mathbb{R}_+}W_g(f)\lrp{\frac{a}{t},\frac{b}{t}}\frac{\phi(t)}{t^{2\gamma+d}}\d t.$$
Using \eqref{eq:norm_Lp_dilatation}  and (\ref{eq:noyau_wavelet_ineq}), this calculation is justified by the fact that
$$\int_{\mathbb{R}_+}\int_{\mathbb{R}^d}|f_t(x)||g_{a,b}(x)|\d \mu_k(x)|\phi(t)|\d t\leq \frac{C_{\phi,2}}{a^{\gamma+d/2}}\|f\|_{L^2(\mathbb{R}^d,\mu_k)}\|g\|_{L^2(\mathbb{R}^d,\mu_k)}<\infty.$$
 This ends the proof of the theorem.
 \end{proof}

We obtain a relation between the Dunkl wavelet transform and the adjoint operator $H^{\ast}_{\phi}$.

\begin{theorem}\label{theo:Wavelet_Hausdorff_adjoint}
Let $g \in L^2(\mathbb{R}^d,\mu_k)$ be a Dunkl wavelet, and let $\phi$ be a measurable function on $\mathbb{R}_+$ satisfying $C_{\phi,2}<\infty$. Then for $f \in L^2(\mathbb{R}^d,\mu_k)$ we have
$$W_g(H^{\ast}_{\phi}f)(a,b)= \int_{\mathbb{R}_+}W_g(f)(ta,tb)\overline{\phi(t)}\d t.$$
\end{theorem}

\begin{proof}
Let $g \in L^2(\mathbb{R}^d,\mu_k)$ be a Dunkl wavelet, and let $f \in L^2(\mathbb{R}^d,\mu_k)$.
From \eqref{eq:bdd_adjoint_Hausdorff_Lp} we have $H^{\ast}_{\phi}f\in L^2(\mathbb{R}^d,\mu_k)$. Then by \eqref{eq:H_phi_Adjoint_Hausdorff} and \eqref{eq:def_wavelet_integral}, we get
\begin{align*}
W_g(H^{\ast}_{\phi}f)(a,b) &=\int_{\mathbb{R}^d}H^{\ast}_{\phi}f(x)g_{a,b}(x)\d \mu_k(x)\\
&=\int_{\mathbb{R}^d}\left[\int_{\mathbb{R}_+}f(tx)\overline{\phi(t)}\d t\right]g_{a,b}(x)\d \mu_k(x)
\\&=\int_{\mathbb{R}_+}\left[\int_{\mathbb{R}^d}f_{1/t}(x)g_{a,b}(x)\d \mu_k(x)\right]\frac{\overline{\phi(t)}}{t^{2\gamma+d}}\d t
\\&=\int_{\mathbb{R}_+}W_g(f_{1/t})(a,b)\frac{\overline{\phi(t)}}{t^{2\gamma+d}}\d t.
\end{align*}
According to (\ref{WDil}) we have
$$W_g(f_{1/t})(a,b)=t^{2\gamma+d}W_g(f)(ta,tb).$$
Therefore we deduce that
$$W_g(H^{\ast}_{\phi}f)(a,b)= \int_{\mathbb{R}_+}W_g(f)(ta,tb)\overline{\phi(t)}\d t.$$
Using \eqref{eq:norm_Lp_dilatation} and (\ref{eq:noyau_wavelet_ineq}), this calculation is justified by the fact that
$$\int_{\mathbb{R}_+}\int_{\mathbb{R}^d}|f_{1/t}(x)||g_{a,b}(x)|\d \mu_k(x)\frac{|\phi(t)|}{t^{2\gamma+d}}\d t\leq \frac{C_{\phi,2}}{a^{\gamma+d/2}}\|f\|_{L^2(\mathbb{R}^d,\mu_k)}\|g\|_{L^2(\mathbb{R}^d,\mu_k)}<\infty.$$
This ends the proof of the theorem.
\end{proof}

\begin{remark}\label{rqe:wavelet_any_window}\rm
The admissibility condition \eqref{eq:wavelet_Admissibility_condition} is not used in the proofs of Theorems \ref{theo:Wavelet_Hausdorff} and \ref{theo:Wavelet_Hausdorff_adjoint}. Hence, if $W_g(f)$ is defined by \eqref{eq:def_wavelet_integral} for every $g\in L^2(\mathbb{R}^d,\mu_k)$, these relations hold for every $g\in L^2(\mathbb{R}^d,\mu_k)$. In \cite{LS-A}, they are obtained as particular cases of relations for the Dunkl--Wigner transform.
\end{remark}

\section{Invertibility, spectrum and frames}\label{sec:Frames}

In this section we write $L^p(\mu_k)$ for $L^p(\mathbb{R}^d,\mu_k)$ and $\|\cdot\|$ for the norm of $L^2(\mu_k)$, and we use the notation of Lemma \ref{lem:Mellin}. We study the invertibility of the operators $I+H_{\psi}$ on $L^p(\mu_k)$, where $I$ is the identity operator, we deduce the spectrum of $H_{\phi}$, and we apply these results to frames of $L^2(\mu_k)$. In the Euclidean case, the invertibility and the spectrum of normal Hausdorff operators were studied by Mirotin \cite{Mi19} by means of their symbol.

Let $1\leq p<\infty$, and let $\psi$ be a measurable function on $\mathbb{R}_+$ such that $C_{\psi,p}<\infty$. We denote by $K_p(v)=\psi(e^v)e^{v(1-(2\gamma+d)(1-\frac{1}{p}))}$ the function associated with $\psi$ in \eqref{eq:Mellin_convolution}, and we define the symbol of $H_{\psi}$ on $L^p(\mu_k)$ by
\begin{equation}\label{eq:symbol_p}
m_{\psi,p}(\xi):=\widehat{K_p}(\xi)=\int_{\mathbb{R}_+}\psi(t)\,t^{-(2\gamma+d)(1-\frac{1}{p})-i\xi}\d t,\quad\xi\in\mathbb{R}.
\end{equation}
Since $\|K_p\|_{L^1(\mathbb{R})}=C_{\psi,p}$, the function $m_{\psi,p}$ is continuous on $\mathbb{R}$, $|m_{\psi,p}|\leq C_{\psi,p}$, and $m_{\psi,p}(\xi)\to0$ as $|\xi|\to\infty$ by the Riemann--Lebesgue lemma. For $p=2$, $m_{\psi,2}$ is the function which appears in Proposition \ref{prop:L2_norm}, and the proof of this proposition shows that $H_{\psi}$ is unitarily equivalent to the multiplication by $m_{\psi,2}(\xi)$ on $L^2(S^{d-1}\times\mathbb{R},\varsigma_k\otimes\d\xi)$.

\begin{lemma}\label{lem:approx_eigen}
Let $1\leq p<\infty$, let $\psi$ be a measurable function on $\mathbb{R}_+$ such that $C_{\psi,p}<\infty$, and let $h$ be a continuous function with compact support on $\mathbb{R}$ such that $\|h\|_{L^p(\mathbb{R})}=\varsigma_k(S^{d-1})^{-1/p}$. For $n\geq1$ and $\xi\in\mathbb{R}$, let $f_{n,\xi}$ be the function in $L^p(\mu_k)$ given by
$$U_pf_{n,\xi}(\theta,u):=n^{-\frac{1}{p}}e^{iu\xi}h\Big(\frac{u}{n}\Big),\quad(\theta,u)\in S^{d-1}\times\mathbb{R}.$$
Then $\|f_{n,\xi}\|_{L^p(\mu_k)}=1$, and
$$\lim_{n\to\infty}\,\sup_{\xi\in\mathbb{R}}\big\|H_{\psi}f_{n,\xi}-m_{\psi,p}(\xi)f_{n,\xi}\big\|_{L^p(\mu_k)}=0.$$
\end{lemma}

\begin{proof}
Since $U_p$ is an isometry, we have $\|f_{n,\xi}\|^p_{L^p(\mu_k)}=\varsigma_k(S^{d-1})\,n^{-1}\int_{\mathbb{R}}|h(u/n)|^p\d u=1$. By \eqref{eq:Mellin_convolution} and \eqref{eq:symbol_p},
\begin{align*}
U_p\big(H_{\psi}f_{n,\xi}-m_{\psi,p}(\xi)f_{n,\xi}\big)(\theta,u)&=n^{-\frac{1}{p}}\int_{\mathbb{R}}\Big[e^{i(u-v)\xi}h\Big(\frac{u-v}{n}\Big)-e^{iu\xi}e^{-iv\xi}h\Big(\frac{u}{n}\Big)\Big]K_p(v)\d v\\
&=n^{-\frac{1}{p}}e^{iu\xi}\int_{\mathbb{R}}\Big[h\Big(\frac{u-v}{n}\Big)-h\Big(\frac{u}{n}\Big)\Big]e^{-iv\xi}K_p(v)\d v.
\end{align*}
Hence, by Minkowski's integral inequality and the change of variables $u=nw$,
\begin{multline*}
\big\|H_{\psi}f_{n,\xi}-m_{\psi,p}(\xi)f_{n,\xi}\big\|_{L^p(\mu_k)}\\
\leq\varsigma_k(S^{d-1})^{\frac{1}{p}}\int_{\mathbb{R}}\Big\|h\Big(\cdot-\frac{v}{n}\Big)-h\Big\|_{L^p(\mathbb{R})}|K_p(v)|\d v,
\end{multline*}
and the right-hand side does not depend on $\xi$. By the continuity of translations in $L^p(\mathbb{R})$, the integrand tends to $0$ for every $v\in\mathbb{R}$, and it is bounded by the integrable function $2\|h\|_{L^p(\mathbb{R})}|K_p|$. The result follows from Lebesgue's dominated convergence theorem.
\end{proof}

\begin{theorem}\label{theo:Wiener_Hausdorff}
Let $1\leq p<\infty$ and let $\psi$ be a measurable function on $\mathbb{R}_+$ such that $C_{\psi,p}<\infty$. Then the operator $I+H_{\psi}$ is invertible on $L^p(\mu_k)$ if and only if
\begin{equation}\label{eq:Wiener_condition}
1+m_{\psi,p}(\xi)\neq0\quad\mbox{for every }\xi\in\mathbb{R}.
\end{equation}
In this case, there exists a measurable function $\chi$ on $\mathbb{R}_+$ such that $C_{\chi,p}<\infty$ and
\begin{equation}\label{eq:inverse_Hausdorff}
(I+H_{\psi})^{-1}=I+H_{\chi}\quad\mbox{on }L^p(\mu_k),\qquad 1+m_{\chi,p}=\frac{1}{1+m_{\psi,p}}.
\end{equation}
\end{theorem}

\begin{proof}
Assume that \eqref{eq:Wiener_condition} holds. The function $1+m_{\psi,p}$ is the Fourier transform of the measure $\delta_0+K_p(v)\d v$, where $\delta_0$ is the Dirac measure at $0$. By Wiener's theorem (see \cite[Proposition 8.1]{BS20}), there exists $K'\in L^1(\mathbb{R})$ such that $(1+m_{\psi,p})(1+\widehat{K'})=1$ on $\mathbb{R}$, that is, $(\delta_0+K_p)\ast(\delta_0+K')=\delta_0$. Let
$$\chi(t):=K'(\log t)\,t^{(2\gamma+d)(1-\frac{1}{p})-1},\quad t>0.$$
Then $\chi$ is measurable, and the function associated with $\chi$ in \eqref{eq:Mellin_convolution} is $K'$. Hence $C_{\chi,p}=\|K'\|_{L^1(\mathbb{R})}$ is finite, and $m_{\chi,p}=\widehat{K'}$. By \eqref{eq:Mellin_convolution}, the operators $U_p(I+H_{\psi})U^{-1}_p$ and $U_p(I+H_{\chi})U^{-1}_p$ are the convolutions, in the variable $u$, with the measures $\delta_0+K_p$ and $\delta_0+K'$, which are bounded on $L^p(S^{d-1}\times\mathbb{R},\varsigma_k\otimes\d u)$ by Young's inequality. Since these convolutions commute and their product is the convolution with $\delta_0$, we deduce \eqref{eq:inverse_Hausdorff}.

Conversely, assume that $1+m_{\psi,p}(\xi_0)=0$ for some $\xi_0\in\mathbb{R}$, and let $f_n:=f_{n,\xi_0}$ be the functions of Lemma \ref{lem:approx_eigen}. Then $\|f_n\|_{L^p(\mu_k)}=1$ and
$$\|(I+H_{\psi})f_n\|_{L^p(\mu_k)}=\big\|H_{\psi}f_n-m_{\psi,p}(\xi_0)f_n\big\|_{L^p(\mu_k)}\longrightarrow0\quad\mbox{as }n\to\infty,$$
hence $I+H_{\psi}$ is not invertible on $L^p(\mu_k)$.
\end{proof}

\begin{corollary}\label{cor:spectrum}
Let $1\leq p<\infty$ and let $\phi$ be a measurable function on $\mathbb{R}_+$ such that $C_{\phi,p}<\infty$. Then the spectrum of $H_{\phi}$ on $L^p(\mu_k)$ is the compact set
$$\sigma_{L^p(\mu_k)}(H_{\phi})=m_{\phi,p}(\mathbb{R})\cup\{0\},$$
and every point of this set is an approximate eigenvalue of $H_{\phi}$. In particular, $H_{\phi}$ is not bounded from below on $L^p(\mu_k)$. Moreover, if $\phi$ is not equal to $0$ almost everywhere, then $H_{\phi}$ is not compact on $L^p(\mu_k)$.
\end{corollary}

\begin{proof}
Since $m_{\phi,p}$ is continuous and tends to $0$ at infinity, the set $m_{\phi,p}(\mathbb{R})\cup\{0\}$ is compact. Let $\lambda\in\mathbb{C}\backslash\{0\}$. We have $\lambda I-H_{\phi}=\lambda(I+H_{-\phi/\lambda})$ and $m_{-\phi/\lambda,p}=-m_{\phi,p}/\lambda$, hence, by Theorem \ref{theo:Wiener_Hausdorff}, $\lambda I-H_{\phi}$ is invertible if and only if $\lambda\notin m_{\phi,p}(\mathbb{R})$. By Lemma \ref{lem:approx_eigen}, every point of $m_{\phi,p}(\mathbb{R})$ is an approximate eigenvalue of $H_{\phi}$. For $\lambda=0$, we choose $\xi_n\in\mathbb{R}$ such that $|\xi_n|\to\infty$, and by Lemma \ref{lem:approx_eigen} the functions $f_n:=f_{n,\xi_n}$ satisfy $\|f_n\|_{L^p(\mu_k)}=1$ and
$$\|H_{\phi}f_n\|_{L^p(\mu_k)}\leq|m_{\phi,p}(\xi_n)|+\sup_{\xi\in\mathbb{R}}\big\|H_{\phi}f_{n,\xi}-m_{\phi,p}(\xi)f_{n,\xi}\big\|_{L^p(\mu_k)}\longrightarrow0.$$
This proves the first two assertions. If $H_{\phi}$ were compact, its spectrum would be countable. Since $m_{\phi,p}(\mathbb{R})$ is connected, it would be reduced to one point, and since $m_{\phi,p}(\xi)\to0$ as $|\xi|\to\infty$, we would get $m_{\phi,p}=0$. Then $K_p=0$ almost everywhere by the injectivity of the Fourier transform on $L^1(\mathbb{R})$, that is, $\phi=0$ almost everywhere.
\end{proof}

For nonnegative $\phi$, we have $|m_{\phi,p}(\xi)|\leq m_{\phi,p}(0)=C_{\phi,p}$, so that, by Proposition \ref{prop:sharp_norms_A}, the norm of $H_{\phi}$ on $L^p(\mu_k)$ is equal to its spectral radius.

\begin{example}\label{ex:Hardy_spectrum}\rm
Let $1<p<\infty$, $p':=\frac{p}{p-1}$, and let $\mH_k$ be the Dunkl--Hardy operator, that is, the operator $H_{\phi}$ with $\phi(t)=\frac{1}{t}\mathbb{1}_{(1,\infty)}(t)$, given by $\mH_kf(x)=\int_1^{\infty}f\big(\frac{x}{t}\big)\frac{\d t}{t^{2\gamma+d+1}}$. A direct computation gives
$$m_{\phi,p}(\xi)=\int_1^{\infty}t^{-1-\frac{2\gamma+d}{p'}-i\xi}\d t=\frac{1}{\frac{2\gamma+d}{p'}+i\xi},\quad\xi\in\mathbb{R}.$$
When $\xi$ runs over $\mathbb{R}$, $m_{\phi,p}(\xi)$ describes the circle of center $\frac{p'}{2(2\gamma+d)}$ and radius $\frac{p'}{2(2\gamma+d)}$, except the point $0$. By Corollary \ref{cor:spectrum}, we deduce that
$$\sigma_{L^p(\mu_k)}(\mH_k)=\Big\{\lambda\in\mathbb{C}:\ \Big|\lambda-\frac{p'}{2(2\gamma+d)}\Big|=\frac{p'}{2(2\gamma+d)}\Big\}.$$
Let now $\lambda\in\mathbb{C}$ be such that $\mathrm{Re}\,\lambda\neq\frac{2\gamma+d}{p'}$. Then
$$1-\lambda\,m_{\phi,p}(\xi)=\frac{\frac{2\gamma+d}{p'}-\lambda+i\xi}{\frac{2\gamma+d}{p'}+i\xi}\neq0,\quad\xi\in\mathbb{R},$$
and the inverse of $I-\lambda\mH_k$ on $L^p(\mu_k)$ is given by
$$(I-\lambda\mH_k)^{-1}f(x)=\begin{cases}f(x)+\lambda\displaystyle\int_1^{\infty}f\Big(\frac{x}{t}\Big)\frac{\d t}{t^{2\gamma+d+1-\lambda}} &\mbox{if }\mathrm{Re}\,\lambda<\frac{2\gamma+d}{p'},\\[4mm]
f(x)-\lambda\displaystyle\int_0^1f\Big(\frac{x}{t}\Big)\frac{\d t}{t^{2\gamma+d+1-\lambda}} &\mbox{if }\mathrm{Re}\,\lambda>\frac{2\gamma+d}{p'}.\end{cases}$$
Indeed, in the first case we take $\chi(t)=\lambda t^{\lambda-1}\mathbb{1}_{(1,\infty)}(t)$, in the second case $\chi(t)=-\lambda t^{\lambda-1}\mathbb{1}_{(0,1)}(t)$, and in both cases $C_{\chi,p}<\infty$ and
$$m_{\chi,p}(\xi)=\frac{\lambda}{\frac{2\gamma+d}{p'}-\lambda+i\xi},\qquad(1-\lambda\,m_{\phi,p})(1+m_{\chi,p})=1.$$
For $k=0$ and $d=1$, we have $\mH_0f(x)=\frac{1}{x}\int_0^xf(y)\d y$, and the spectrum is the circle of center $\frac{p'}{2}$ and radius $\frac{p'}{2}$; compare with the examples of Ces\`aro operators in \cite{Mi19}.
\end{example}

We now turn to frames. Recall that a family $\{g_j\}_{j\in J}$ in $L^2(\mu_k)$ is a frame of $L^2(\mu_k)$ if there exist two constants $0<A\leq B$ such that
$$A\|f\|^2\leq\sum_{j\in J}|\langle f,g_j\rangle|^2\leq B\|f\|^2,\quad f\in L^2(\mu_k).$$
In this case, the frame operator $Sf:=\sum_{j\in J}\langle f,g_j\rangle g_j$ is bounded, positive and invertible on $L^2(\mu_k)$, and $\{S^{-1}g_j\}_{j\in J}$ is the canonical dual frame, see \cite[Chapter 5]{Chr16}. Note also that the change of variables $s=1/t$ in \eqref{eq:H_phi_Adjoint_Hausdorff} gives
\begin{equation}\label{eq:adjoint_as_Hausdorff}
H^{\ast}_{\phi}=H_{\phi^{\flat}},\qquad\phi^{\flat}(s):=\overline{\phi(1/s)}\,s^{2\gamma+d-2},
\end{equation}
and that $C_{\phi^{\flat},2}=C_{\phi,2}$.

\begin{corollary}\label{cor:frames}
Let $\{g_j\}_{j\in J}$ be a frame of $L^2(\mu_k)$ with bounds $0<A\leq B$ and frame operator $S$.
\begin{enumerate}[label=(\roman*)]
\item Let $\phi$ be a measurable function on $\mathbb{R}_+$ such that $C_{\phi,2}<\infty$. Then neither $\{H_{\phi}g_j\}_{j\in J}$ nor $\{H^{\ast}_{\phi}g_j\}_{j\in J}$ is a frame of $L^2(\mu_k)$.
\item Let $\psi$ be a measurable function on $\mathbb{R}_+$ such that $C_{\psi,2}<\infty$, and put $T:=I+H_{\psi}$. Then $\{Tg_j\}_{j\in J}$ is a frame of $L^2(\mu_k)$ if and only if $1+m_{\psi,2}$ does not vanish on $\mathbb{R}$. In this case, its frame bounds are
$$A\inf_{\xi\in\mathbb{R}}|1+m_{\psi,2}(\xi)|^2\quad\mbox{and}\quad B\sup_{\xi\in\mathbb{R}}|1+m_{\psi,2}(\xi)|^2,$$
its frame operator is $TST^{\ast}$, and its canonical dual frame is $\{(I+H^{\ast}_{\chi})S^{-1}g_j\}_{j\in J}$, where $\chi$ is the function given by Theorem \ref{theo:Wiener_Hausdorff} for $p=2$.
\end{enumerate}
\end{corollary}

\begin{proof}
Let $R$ be a bounded operator on $L^2(\mu_k)$. For $f\in L^2(\mu_k)$, we have $\sum_{j\in J}|\langle f,Rg_j\rangle|^2=\sum_{j\in J}|\langle R^{\ast}f,g_j\rangle|^2$, hence
\begin{equation}\label{eq:frame_transfer}
A\|R^{\ast}f\|^2\leq\sum_{j\in J}|\langle f,Rg_j\rangle|^2\leq B\|R^{\ast}f\|^2.
\end{equation}
Therefore $\{Rg_j\}_{j\in J}$ is a frame of $L^2(\mu_k)$ if and only if $R^{\ast}$ is bounded from below.

(i) By Theorem \ref{theo:Hausdorff_adjoint_formula} and \eqref{eq:adjoint_as_Hausdorff}, the adjoints of $H_{\phi}$ and $H^{\ast}_{\phi}$ are $H_{\phi^{\flat}}$ and $H_{\phi}$, which are not bounded from below by Corollary \ref{cor:spectrum}.

(ii) The operator $T^{\ast}=I+H^{\ast}_{\psi}$ is unitarily equivalent to the multiplication by $\overline{1+m_{\psi,2}(\xi)}$ on $L^2(S^{d-1}\times\mathbb{R},\varsigma_k\otimes\d\xi)$. Hence
$$\inf_{\xi\in\mathbb{R}}|1+m_{\psi,2}(\xi)|\,\|f\|\leq\|T^{\ast}f\|\leq\sup_{\xi\in\mathbb{R}}|1+m_{\psi,2}(\xi)|\,\|f\|,\quad f\in L^2(\mu_k),$$
and $T^{\ast}$ is bounded from below if and only if the infimum is positive. Since $1+m_{\psi,2}$ is continuous and tends to $1$ at infinity, this is the case if and only if $1+m_{\psi,2}$ does not vanish on $\mathbb{R}$, and the frame bounds follow from \eqref{eq:frame_transfer}. Next, for $f\in L^2(\mu_k)$,
$$\sum_{j\in J}\langle f,Tg_j\rangle Tg_j=T\Big(\sum_{j\in J}\langle T^{\ast}f,g_j\rangle g_j\Big)=TST^{\ast}f.$$
Finally, the canonical dual frame is $\{(TST^{\ast})^{-1}Tg_j\}_{j\in J}=\{(T^{\ast})^{-1}S^{-1}g_j\}_{j\in J}$, and by Theorem \ref{theo:Wiener_Hausdorff} and Theorem \ref{theo:Hausdorff_adjoint_formula}, $(T^{\ast})^{-1}=\big((I+H_{\psi})^{-1}\big)^{\ast}=(I+H_{\chi})^{\ast}=I+H^{\ast}_{\chi}$.
\end{proof}

\begin{remark}\label{rqe:frames_wavelet}\rm
Let $g\in L^2(\mu_k)$ be a Dunkl wavelet, and let $\psi$ be a measurable function on $\mathbb{R}_+$ such that $C_{\psi,2}<\infty$ and $1+m_{\psi,2}$ does not vanish on $\mathbb{R}$. For $f\in L^2(\mu_k)$, Theorem \ref{theo:Wavelet_Hausdorff_adjoint} gives
$$W_g\big((I+H^{\ast}_{\psi})f\big)(a,b)=W_g(f)(a,b)+\int_{\mathbb{R}_+}W_g(f)(ta,tb)\overline{\psi(t)}\d t,\quad(a,b)\in\mathbb{R}_+\times\mathbb{R}^d,$$
and by Theorem \ref{theo:Wavelet_parseval_plancherel_formulas} and the proof of Corollary \ref{cor:frames} (ii), we obtain
\begin{multline*}
\omega_g\inf_{\xi\in\mathbb{R}}|1+m_{\psi,2}(\xi)|^2\|f\|^2\leq\int_{\mathbb{R}_+}\int_{\mathbb{R}^d}\Big|W_g(f)(a,b)+\int_{\mathbb{R}_+}W_g(f)(ta,tb)\overline{\psi(t)}\d t\Big|^2\d\nu_k(a,b)\\
\leq\omega_g\sup_{\xi\in\mathbb{R}}|1+m_{\psi,2}(\xi)|^2\|f\|^2.
\end{multline*}
Since $W_g(f)(a,b)=\langle f,\overline{g_{a,b}}\rangle$, these inequalities are the continuous analogue of Corollary \ref{cor:frames} (ii) for the family $\{(I+H_{\psi})\overline{g_{a,b}}\}_{(a,b)\in\mathbb{R}_+\times\mathbb{R}^d}$, with respect to the measure $\nu_k$.
\end{remark}

\section{Concluding remarks}\label{sec:Conclusion}

It would be natural to replace the scalar dilations by matrix dilations which commute with the reflection group $G$. Another direction is the study of discrete Dunkl wavelet frames in connection with discrete Hausdorff operators, whose kernels are supported by a geometric sequence.

\section*{Declarations}
\noindent\textbf{Data availability} Data sharing is not applicable to this article, as no datasets were generated or analyzed during the current study.\vspace{2mm}\\
\textbf{Funding} The authors did not receive support from any organization for the submitted work.\vspace{2mm}\\
\textbf{Conflict of interest} The authors declare that they have no competing interests.\vspace{2mm}\\
\textbf{Ethical conduct} Not applicable.

\end{document}